\documentclass[11pt,letterpaper,twoside,leqno]{amsart}

\usepackage{amssymb,mathtools}
\usepackage[
  letterpaper,
  textwidth=6.5in,
  textheight=680pt,
  top=70pt,
  headheight=8pt,
  headsep=14pt,
  footskip=12pt
]{geometry}
\usepackage[unicode,hidelinks]{hyperref}
\hypersetup{
  pdftitle={A cohomological obstruction to to the approximation property in H-infinity},
  pdfauthor={Rui Liu and Jie Shen}
}

\newtheorem{lem}{Lemma}
\newtheorem*{theorem}{Theorem}
\newtheorem*{corollary}{Corollary}

\newcommand{\B}{\mathcal{B}}
\newcommand{\K}{\mathcal{K}}
\newcommand{\I}{\mathcal{I}}
\newcommand{\M}{\mathcal{M}}
\newcommand{\E}{\mathcal{E}}
\newcommand{\T}{\mathbb{T}}
\newcommand{\D}{\mathbb{D}}
\newcommand{\Ha}{H^\infty}
\newcommand{\Cal}{\operatorname{Cal}}
\newcommand{\inj}{\mathbin{\widehat{\otimes}_{\varepsilon}}}
\newcommand{\ind}{\mathbf{1}}
\newcommand{\HH}{H^1_{\mathrm{cont}}}
\newcommand{\corona}{\ell_\infty/c_0}
\newcommand{\dd}{\,d\sigma}

\title{A cohomological obstruction to the approximation property in \(H^\infty(\D)\)}

\author{Rui Liu}
\address{School of Mathematical Sciences and LPMC, Nankai University,
  Tianjin 300071, P.R. China}
\email{ruiliu@nankai.edu.cn}

\author{Jie Shen}
\address{School of Mathematical Sciences and LPMC, Nankai University,
  Tianjin 300071, P.R. China}
\email{1710064@mail.nankai.edu.cn}

\date{December 13, 2026}
\thanks{The authors were partially supported by the National Natural Science
  Foundation of China (Grant Nos.~12471131 and~12071230).}

\begin{document}

  \begin{abstract}
    For the Banach space \(X\) arising in the Taylor realization of \(H^\infty(\D)\) as a Calkin algebra,
    we construct an outer derivation on \(\B(X)\) which becomes inner
    when the coefficient module is enlarged.
    It follows that \(H^\infty(\D)\) does not have the approximation property and
    that the disc algebra \(A(\D)\) does not have the uniform approximation property.
  \end{abstract}

  \maketitle

  \begingroup
    \noindent\textbf{Authors' note.}
    This note grew out of our discussions with GPT-6.3~Astra (OpenAI) on Hochschild cohomology.
    For the algebraic foundations of cohomology,
    we used private lecture notes prepared for us by GPT-6 (OpenAI).
    For cohomology in Banach spaces,
    we referred to the book \emph{Homological Methods in Banach Space Theory}
    by Cabello Sánchez and Castillo~\cite{CC}.
    In the course of this study, we discussed the approximation property of \(\Ha(\D)\)
    with GPT-6.3~Astra, 6.2~Astra, 6~Astra, and 5.6~Sol (OpenAI).
    
    Our original purpose was to study Hochschild cohomology.
    The result presented here arose unexpectedly from these discussions.
    We circulate this note solely for mathematical discussion and do not intend
    to submit this result for publication in a journal.
    We take responsibility for the mathematical content of this note.
    The Lean~4 code and the list of assumptions used in the verification are available at
    \url{https://github.com/JoesephShen/AP_in_Hinfty-Lean-4}.
    \par
  \endgroup
  \bigskip
  \bigskip
  \setlength{\abovedisplayskip}{5pt plus 2pt minus 2pt}
  \setlength{\belowdisplayskip}{5pt plus 2pt minus 2pt}

  Recall that a Banach space has the approximation property (AP)
  if the identity operator can be approximated uniformly on compact subsets by finite-rank operators.
  In \cite[Questions~7 and~8]{L}, Lindenstrauss asked whether \(\Ha=\Ha(\D)\) has the AP
  and whether the disc algebra \(A(\D)\) has the uniform approximation property (UAP).
  In this note, we give negative answers to both questions.

  Let \(X\) be the Banach space constructed in \cite[Theorem~1.1 and Corollary~10.30(i)]{LS}
  for the Taylor system \(A_N=\Ha/z^{N+1}\Ha\).
  Denote by \(\B(X)\) and \(\K(X)\) the spaces of bounded
  and compact operators on \(X\), respectively.
  By the construction of \(X\), there are contractive unital homomorphisms
  \[ \Ha \xrightarrow{\,s\,} \B(X) \xrightarrow{\,p\,} \Ha,\qquad ps=I,\quad \ker p=\K(X),\qquad M_f=s(f). \]
  Thus the Calkin algebra \(\Cal(X)=\B(X)/\K(X)\) is isometrically isomorphic to \(\Ha\).

  Our starting point was a characterization of the AP in terms of Hochschild cohomology.
  Selivanov \cite[Theorem~4(i)]{S} proved that a Banach space \(Y\) has the AP
  if and only if \(H^2_{\mathrm{cont}}(\mathcal{N}(Y),\mathbb{C}_0)=0\).
  Here \(\mathcal{N}(Y)\) denotes the algebra of nuclear operators on \(Y\) equipped with the nuclear norm,
  and both module actions on \(\mathbb{C}_0\) are trivial.

  In the setting of the above Calkin algebra,
  we first considered the subalgebra
  \[ \mathcal{A} = \{a\in\mathcal{N}(\B(X)) : a|_{\K(X)}=0\}. \]
  For \(a,b\in\mathcal{A}\), let \(a=\sum_i S_i\otimes\phi_i\) be a nuclear
  representation of \(a\) and define \({c(a,b)=\sum_i\phi_i(bS_i)}\).
  For this trace cocycle, we have
  \[ \Ha\text{ has the AP} \quad\Longleftrightarrow\quad [c]=0\text{ in }H^2_{\mathrm{cont}}(\mathcal{A},\mathbb{C}_0). \]
  Indeed, substituting a nuclear representation of \(b\) in the definition
  of \(c(a,b)\) gives the same expression with \(a\) and \(b\) interchanged.
  Thus \(c\) is well defined.
  Moreover, \(c(ab,d)=c(a,bd)\) for all \(a,b,d\in\mathcal{A}\).
  Suppose that \(\Ha\) has the AP.
  Since \(b=bsp\), we have \(c(a,b)=\operatorname{tr}(p\circ ab\circ s)\).
  Conversely, suppose that \(c(a,b)=h(ab)\) for some \(h\in\mathcal{A}^*\).
  For \(f\in\Ha\) and \(\phi\in(\Ha)^*\), take \(a=M_f\otimes\lambda\) and \(b=I_X\otimes p^*\phi\),
  where \(\lambda(T)=p(T)(0)\).
  Then \(h(s(f\otimes\phi)p)=\phi(f)\).
  By continuity, the tensor trace factors through \(\mathcal{N}(\Ha)\).
  It follows from Grothendieck's criterion~\cite{G} that \(\Ha\) has the AP.

  This led us to ask whether, by changing the coefficient module,
  we could obtain an obstruction to the AP in the first Hochschild cohomology group.

  \medskip
  \noindent\textbf{The obstruction.}
  Let \((x_k)\) be a weakly null sequence of unit vectors in \(X\).
  Define the closed left ideal \(\I\) and the corresponding quotient map \(\pi\) by
  \[ \I = \{T\in\B(X) : \|Tx_k\|\to 0\},\qquad \pi\colon \B(X) \longrightarrow \B(X)/\I. \]
  Since \(\Cal(X)\) is commutative, every commutator in \(\B(X)\) belongs to \(\K(X)\subseteq\I\).
  Thus \(\I\) is a two-sided ideal.
  Consider the following complex of Banach \(\B(X)\)-bimodules
  \begin{equation}\label{cx}
    \underbrace{\B(X) \inj \I}_{\M}
    \;\longrightarrow\;
    \underbrace{\B(X) \inj \B(X)}_{\E}
    \;\xrightarrow{\,I\otimes\pi\,}\;
    \B(X) \inj (\B(X)/\I).
  \end{equation}
  Here the first map is the canonical isometric embedding,
  and the left and right actions of \(\B(X)\) are given by multiplication on the first factor.

  \begin{lem}\label{ob}
    If either \(\B(X)\) or \(\Ha\) has the AP, then the complex \eqref{cx} is exact at \(\E\).
    For any cocycle \(F\) of \eqref{cx},
    the derivation \(d_F(T)=T\cdot F-F\cdot T\) takes values in \(\M\) and satisfies
    \[ \operatorname{dist}(d_F,\operatorname{Inn}(\B(X),\M)) \ge \operatorname{dist}(F,\M). \]
  \end{lem}

  \begin{proof}
    We first observe that \eqref{cx} is exact in the middle whenever
    the first tensor factor is replaced by a Banach space \(Y\) having the AP.
    Indeed, we may regard a cocycle \(F\) as a compact operator from \(\B(X)^*\) into \(Y\).
    Since \(Y\) has the AP, we can approximate the identity on \(Y\)
    by finite-rank operators uniformly on the closure of \(F(B_{\B(X)^*})\).
    Thus \(F\) can be approximated in the injective norm by tensors of the form \((S\otimes I)F\),
    where \(S\) is a finite-rank operator on \(Y\).
    Since \((y^*\otimes I)F\in\I\) for every \(y^*\in Y^*\), each such tensor belongs to \(Y\otimes\I\).
    Hence \(F\in Y \inj \I\).

    Let \(P_n\) be the partial sum projections associated with the shrinking
    finite-dimensional decomposition of \(X\) in \cite[Lemma~7.9]{LS}.
    For every \(K\in\K(X)\), the compactness of \(K\) and \(K^*\) gives \(\|P_nKP_n-K\|\to0\).
    Since the maps \(K\mapsto P_nKP_n\) are uniformly bounded and of finite rank, \(\K(X)\) has the AP.
    It follows from \(\B(X)=s(\Ha)\oplus\K(X)\) that if \(\Ha\) has the AP, then so does \(\B(X)\).
    This proves the first assertion.

    Now let \(F\) be a cocycle of \eqref{cx} and let \(T\in\B(X)\).
    Since the map \(U\mapsto[T,U]\) takes values in \(\K(X)\),
    \(d_F(T)\) is a cocycle for the complex with first factor \(\K(X)\).
    By the preceding argument, \(d_F(T)\in\K(X) \inj \I\subseteq\M\).

    To prove the inequality, choose \(x\in X\) and \(\ell\in X^*\) of norm one such that \(\ell(x)=1\),
    and let \(\xi(U)=\ell(Ux)\).
    For \(H\in\M\), put \(G=F-H\).
    Given \(\phi\in B_{\B(X)^*}\), let \(U=(I\otimes\phi)G\).
    For every \(y\in B_X\), we have
    \[ [y\otimes\ell,U]x = \xi(U)y - Uy. \]
    Taking the supremum over \(y\in B_X\) and \(\phi\in B_{\B(X)^*}\), we obtain
    \[ \|G-I_X\otimes(\xi\otimes I)G\|_\varepsilon \le \|d_G\|. \]
    Since \(I_X\otimes(\xi\otimes I)G\in\M\), we have \(\operatorname{dist}(F,\M)\le\|d_F-d_H\|\).
    The desired inequality follows by taking the infimum over \(H\in\M\).
  \end{proof}

  \medskip
  \noindent\textbf{The Taylor test.}
  We next construct the weakly null sequence \((x_k)\) used in the definition of \(\I\).
  We identify functions in \(\Ha\) with their boundary values on \(\T\)
  and denote by \(\sigma\) the normalized Haar measure on \(\T\).
  We first choose analytic functions \(h_k\)
  and nonnegative trigonometric polynomials \(W_k\) of mean one and degree \(d_k-1\) such that
  \begin{equation}\label{window}
    \sum_k |h_k| \le 1,\qquad
    \int_{\T} \left(|1-h_k| + \sum_{j\ne k} |h_j|\right) W_k\dd \to 0.
  \end{equation}
  To this end, let \(\epsilon_k=2^{-k^2}\) and put
  \[ H_k(z) = \frac{\epsilon_k}{\epsilon_k+1-z},\qquad h_k = (H_k-H_{k+1})^2. \]
  Since \(\Re(H_k/H_{k+1})\ge1\) on \(\D\), we have \(|h_k|\le |H_k|^2-|H_{k+1}|^2\).
  Summing over \(k\) gives the first inequality in \eqref{window}.
  For \(\zeta_k=\exp(i\sqrt{\epsilon_k\epsilon_{k+1}})\), we have \(h_k(\zeta_k)\to1\).
  By Fejér's theorem, we can choose \(d_k\) large enough so that
  \[
    W_k(t) = \frac{1}{d_k}\left|\sum_{r=0}^{d_k-1} (\bar{\zeta}_k t)^r\right|^2,\qquad
    \int_{\T} |1-h_k| W_k\dd \le |1-h_k(\zeta_k)| + 1/k.
  \]
  The second assertion in \eqref{window} now follows from \(\sum_{j\ne k}|h_j|\le |1-h_k|\).

  We will use the following consequence of \eqref{window}.
  For any sequence \((f_j)\) in \(B_{\Ha}\),
  the function \({f=\sum_j h_j f_j}\) belongs to \(B_{\Ha}\) and \(\|f-f_k\|_{L^1(W_k\dd)}\to0\).
  Indeed, the estimate \(\sum_{i\ge j}|h_i|\le |H_j|^2\) gives locally uniform convergence
  on \(\D\) and the corresponding boundary values almost everywhere on \(\T\).

  Let \((m_k)\) be a sequence of nonnegative integers to be chosen later.

  For each \(k\), put \(N_k=m_k+d_k-1\) and define
  \begin{equation}\label{coeff}
    \lambda_k(f) = \int_{\T} \bar{t}^{\,m_k} f(t) W_k(t)\dd(t).
  \end{equation}
  Since \(\lambda_k\) vanishes on \(z^{N_k+1}\Ha\) and \(\lambda_k(z^{m_k})=1\),
  it induces a norm-one functional on \(A_{N_k}\), which we also denote by \(\lambda_k\).
  By the construction of the core probes in \cite[Lemmas~6.2, 6.3 and \mbox{Theorem~6.7}]{LS},
  there are isometries \(j_k\colon A_{N_k}^*\to X\) supported on strictly increasing ranks
  such that \({M_f j_k\phi=j_k(\phi\circ R_f)}\).
  Here \(R_f\) denotes multiplication on \(A_{N_k}\) by the image of \(f\).
  Since the decomposition of \(X\) is shrinking,
  \(x_k=j_k\lambda_k\) defines a weakly null sequence of unit vectors in \(X\).
  It follows from the definition of the quotient norm on \(A_{N_k}\) that
  \begin{equation}\label{orbit}
    \|M_f x_k\| = \sup_{g\in B_{\Ha}} |\lambda_k(fg)|
    \le \int_{\T} |f| W_k\dd,\qquad M_{z^{N_k+1}}x_k = 0.
  \end{equation}
  We claim that the map defined on elementary tensors by
  \begin{equation}\label{test}
    \Lambda(T\otimes U) = \bigl[(\lambda_k(p(T)p(U)))_k\bigr] \in \corona
  \end{equation}
  extends to a contraction on \(\E\) which vanishes on \(\M\).
  Indeed, by considering point evaluations,
  we see that the multiplication map \(\Ha\inj \Ha\to\Ha\) is contractive.
  Thus \(\Lambda\) extends to a contraction on \(\E\).
  If \(U\in\I\), then \(\|M_{p(U)}x_k\|\to0\),
  since \(U-M_{p(U)}\) is compact and \((x_k)\) is weakly null.
  By \eqref{orbit}, \(\Lambda(T\otimes U)=0\) for every \(T\in\B(X)\).
  Hence \(\Lambda\) vanishes on \(\M\).

  \medskip
  \noindent\textbf{A tree average.}
  We now use the averaging method of Enflo~\cite{E}, Davie~\cite{D} and Szankowski~\cite{Sz}.
  For each \(l\ge1\), let \(\Omega_l\) be the product of copies of \(\T\) indexed by the vertices
  of the binary tree of depth \(l\), where the root has depth zero.
  We order the vertices recursively by taking first the left subtree,
  then the right subtree and finally the root.
  As in \cite{AM}, a frequency is said to be positive if its last nonzero coordinate is positive.

  Let \(Y\) be the space of all bounded Borel functions
  on \(\bigsqcup_{l\ge1}\Omega_l\) equipped with the supremum norm.
  Denote by \(E\) the subspace of \(Y\) consisting of functions
  having no negative frequencies on each \(\Omega_l\).
  Let \(Z\) be the norm closure in \(Y\) of the set of functions having only strictly
  positive frequencies on \(\Omega_l\) for all sufficiently large \(l\).
  Put
  \[ Q = (E \inj Y)/(E \inj Z),\qquad \Delta[G] = \left[\left(\int_{\Omega_l} G(y,y)\,dy\right)_l\right]. \]
  By considering point evaluations,
  we see that the injective norm of a kernel coincides with its uniform norm.
  Moreover, Fejér approximation in \(L^1(\Omega_l)\) on each component gives \(EZ\subset Z\).
  Thus \(\Delta\) is a well-defined contraction from \(Q\) into \(\corona\).

  \begin{lem}\label{tree}
    There exists a norm-one element \([G]\) of \(Q\) such that
    \(G(x,\cdot)\in Z\) for every~\(x\) and \(\Delta[G]=[1]\).
  \end{lem}

  \begin{proof}
    For each vertex \(v\), denote by \(\omega_v\) and \(\eta_v\)
    the coordinates of \(x\) and \(y\) at \(v\), respectively.
    We first assign a label to each vertex, starting with the leaves.
    At depth \(l\), let \(q=2^{10}4^l\) and divide \(\T\) into \(q\)
    equal half-open arcs indexed by \(\mathbb{F}_q\).
    The labels at this depth belong to \(\mathbb{F}_q^2\).
    For a missing vertex we use an additional symbol as its label and set its coordinate equal to zero.

    For each possible pair \(c=(b_{v0},b_{v1})\) of labels of the two children of \(v\),
    choose a distinct polynomial \(P_c\) over \(\mathbb{F}_q\) of degree at most four.
    This is possible since each child has at most \((4q)^2+1\) possible labels
    and \((16q^2+1)^2\le q^5\).
    If \(\omega_v\) belongs to the arc indexed by \(i\), let \(b_v(x)=(i,P_c(i))\).
    We make the same choices for all trees.
    For two distinct pairs \(c,c'\), the set \(A=\{i : P_c(i)=P_{c'}(i)\}\) has at most four elements.
    If \(c=c'\), we put \(A=\varnothing\).

    For each \(v\), let \(s_v\) be the list of labels of the roots
    of the left subtrees already completed along the path to \(v\).
    More precisely, \(s_\varnothing=()\), \(s_{v0}=s_v\) and \(s_{v1}=(s_v,b_{v0})\).
    Define
    \[ K_v(x,y) = \ind_{\{s_v(x)=s_v(y)\}}\omega_v\overline{\eta_v},\qquad L_v = K_v-\tfrac{1}{2}(K_{v0}+K_{v1}). \]
    Since \(s_v\) takes only finitely many values and depends only on the coordinates preceding \(v\),
    summing over the possible values of \(s_v\) gives \(K_v\in E\otimes Y\).
    We claim that
    \begin{equation}\label{weighted}
      \left\|\sum_{|v|=j} a_v[L_v]\right\|_Q \le 8 \qquad (|a_v|\le 1).
    \end{equation}
    It suffices to consider \(x\) and \(y\) for which the corresponding trees
    have depths at least \(j\) and strictly greater than \(j\), respectively.
    Indeed, all the terms vanish if the depth of the first tree is less than \(j\),
    and discarding finitely many components in the second variable does not change the class in \(Q\).

    To prove \eqref{weighted}, we construct a representative \(R\) of the sum on the left-hand side.
    We start with \(R=0\) and consider the vertices of depth at most \(j\) in the order given above.
    At each vertex \(v\), let \(l=|v|\) and let \(A\) correspond
    to the two pairs of child labels for \(x\) and \(y\).
    Denoting the centers of the arcs by \(\xi_i\), we replace \(R\) by \(mR+e\), where
    \[
      m = \prod_{i\in A} \frac{1-z_i}{1-(1-24/q)z_i},\quad
      z_i = \bar{\xi}_i^{\,2}\omega_v\eta_v,\quad
      e =
      \begin{cases}
        a_v L_v & |v|=j, \\
        0       & |v|<j.
      \end{cases}
    \]
    We first show that \((m-1)R\in E \inj Z\) at each step.
    Fix the two pairs of child labels.
    These labels and the preceding terms in \(R\) depend only on the coordinates preceding \(v\).
    On the other hand, the uniformly convergent power series for \(m-1\)
    contains only strictly positive powers of \(\omega_v\eta_v\).
    The assertion follows by taking partial sums,
    summing over the possible pairs of labels and passing to the uniform limit.
    Thus, at the end of the construction, \(R\) represents the sum in \eqref{weighted}.

    We next estimate the norm of \(R\).
    Since each factor in \(m\) has norm \((1-12/q)^{-1}\), we have \(|m|\le1+64/q\).
    Suppose that two distinct pairs of child labels give the same label at \(v\).
    We call this a collision.
    In this case, \(\omega_v\) and \(\eta_v\) belong to the same arc indexed by some \(i\in A\),
    and \(|1-z_i|\le2\pi/q\).
    Hence \(|m|\le(2\pi/24)(1-12/q)^{-3}<1/3\).

    For each of \(x\) and \(y\), we keep a list of labels.
    At a vertex of depth \(j\), we append its label to the list.
    At a vertex of smaller depth, we replace the last two labels by the label of their parent.
    Thus, just before we consider a vertex \(v\) of depth \(j\),
    the two lists are \(s_v(x)\) and \(s_v(y)\).
    Let \(p=1\) if the two lists agree before a given step and \(p=0\) otherwise.
    Define \(p'\) in the same way after this step.
    For \(B(p)=6-2p\), we have
    \[ |m|B(p) + |e| \le (1+100/q)B(p'). \]
    Indeed, in the case of a collision the left-hand side is at most four.
    Suppose that there is no collision.
    If the lists differ before the step, then they still differ after the step and \(e=0\).
    If they agree before the step but differ afterwards, we use \(|e|\le2\).
    It remains to consider the case where the lists agree both before and after the step.
    For \(|v|<j\) we have \(e=0\).
    For \(|v|=j\), the labels of \(v\) and of its two children agree in the two trees.
    Since the second tree has depth greater than \(j\), both children are present in both trees.
    Moreover, the lists \(s_v\), \(s_{v0}\) and \(s_{v1}\) agree for \(x\) and \(y\).
    Subtracting one from each of \(K_v\), \(K_{v0}\) and \(K_{v1}\) in the definition of \(L_v\),
    we obtain \(|L_v|\le4\pi/q\).
    This proves the inequality.
    Applying it successively, we get \(\|R\|_\infty\le6\exp(100\sum_{l\ge0}2^l/(2^{10}4^l))<8\),
    which proves \eqref{weighted}.

    For each vertex \(v\), consider the averages \(2^{-n}\sum_{|w|=n}[K_{vw}]\).
    By \eqref{weighted}, the norm of the difference
    of two successive averages is at most \(8\cdot2^{-n}\).
    Thus the averages converge in \(Q\), and their limits form a harmonic family.
    Let \([G]\) be its value at the root.
    Each average has norm at most one and its image under \(\Delta\) is \([1]\).
    Hence \(\Delta[G]=[1]\) and \(\|[G]\|_Q=1\).
    For each fixed \(x\), evaluation at \(x\) induces a contraction from \(Q\) into \(Y/Z\).
    The image of the average under this contraction is zero
    as soon as \(n\) exceeds the depth of the tree corresponding to \(x\).
    It follows that \(G(x,\cdot)\in Z\) for every~\(x\).
  \end{proof}

  \pagebreak[3]

  \begin{theorem}
    For a suitable choice of \((m_k)\) in \eqref{coeff}, there exists a cocycle \(F\) of \eqref{cx}
    such that \(\operatorname{dist}(F,\M)=1\) and \(d_F\) represents a nonzero element of
    \[ \ker\bigl[\HH(\B(X),\M) \longrightarrow \HH(\B(X),\E)\bigr]. \]
    In particular, neither \(\B(X)\) nor \(\Cal(X)=\Ha(\D)\) has the AP.
  \end{theorem}

  \begin{proof}
    Let \(G\in E \inj Y\) be a representative of the class obtained in Lemma~\ref{tree}.
    We first define a contraction \(Q_{k,a}\colon Y\to C(\T)\) for each \(k\) and \(a\).
    On \(\Omega_k=\T^b\), let \(\mathcal{F}_a\) be the product Fejér kernel
    of degree \(a\) in each variable.
    For \(f\in Y\), define \(Q_{k,a}f\) by restricting the convolution \(\mathcal{F}_a*(f|_{\Omega_k})\)
    to the curve \((t,t^{4a+1},\ldots,t^{(4a+1)^{b-1}})\).
    For every nonzero frequency in \([-2a,2a]^b\),
    the contribution of the last nonzero coordinate dominates
    the sum of the preceding ones in absolute value.
    Thus the restriction preserves the sign of each frequency.
    Comparing opposite frequencies, we obtain
    \[
      \int_{\T} Q_{k,a}f\,Q_{k,a}g\dd
      = \int_{\Omega_k} f\,(\mathcal{F}_a*\mathcal{F}_a*g)
      \longrightarrow \int_{\Omega_k} fg
    \]
    as \(a\to\infty\) for each fixed \(k\),
    where the convergence follows from Fejér approximation in \(L^1(\Omega_k)\).
    Since convolution with \(\mathcal{F}_a\) is an average with respect to a probability measure,
    both diagonal integrals define contractions on kernels.
    By density, the same convergence holds for \(G\).
    For each \(k\), choose \(a_k\) so that the two diagonal integrals for \(G\)
    differ by at most \(1/k\), and put \(Q_k=Q_{k,a_k}\).
    Since \(\Delta[G]=[1]\), we have \(\int_{\T} ((Q_k\otimes Q_k)G)(t,t)\dd(t)\to1\).

    We now take \(m_k=d_k\deg Q_k\) in \eqref{coeff},
    where \(\deg Q_k\) denotes the largest absolute value
    of a frequency occurring in the range of \(Q_k\).
    Define \(V\colon E\to\Ha\) and \(L\colon Y\to\Ha\) by
    \[ Vf = \sum_k h_k(Q_k f)(z^{d_k}),\qquad Lg = \sum_k h_k z^{m_k}(Q_k g)(z^{d_k}). \]
    For \(f\in E\), the polynomial \(Q_k f\) is analytic.
    For \(g\in Y\), our choice of \(m_k\) ensures that
    \({u_k(z)=z^{m_k}(Q_k g)(z^{d_k})}\) is also analytic.
    It follows from \eqref{window} that both \(V\) and \(L\) are contractions.

    We claim that \(sL(Z)\subset\I\).
    Suppose first that \(g\) has only strictly positive frequencies
    on \(\Omega_k\) for all sufficiently large \(k\).
    Then for all such \(k\), every term of \(u_k\) has degree at least \(m_k+d_k=N_k+1\).
    By \eqref{orbit}, \(M_{u_k}x_k=0\).
    It follows from \eqref{orbit} and \eqref{window} that
    \[ \|M_{Lg}x_k\| = \|M_{Lg-u_k}x_k\| \le \int_{\T} |Lg-u_k| W_k\dd \longrightarrow 0. \]
    Since \(\I\) is closed, the claim follows from the definition of \(Z\).

    Let \(F=(sV\otimes sL)G\).
    We show that \(F\) is a cocycle of \eqref{cx}.
    By Lemma~\ref{tree}, \(G(x,\cdot)\in Z\) for every~\(x\).
    Since point evaluations separate the elements of \(E\),
    the image of \(G\) in \(E \inj (Y/Z)\) is zero.
    As \(\pi sL\) factors through \(Y/Z\), we have \((I\otimes\pi)F=0\).
    Moreover, \(sV\otimes sL\) maps \(E \inj Z\) into \(\M\) and is contractive.
    Thus \(\operatorname{dist}(F,\M)\le\|[G]\|_Q=1\).

    To prove the reverse inequality, recall that \(\deg W_k<d_k\).
    Hence the image of \(W_k\dd\) under \(t\mapsto t^{d_k}\) is the normalized Haar measure on \(\T\).
    By \eqref{window}, for \(f\in E\) and \(g\in Y\) we have
    \[
      \lambda_k((Vf)(Lg))
      = \int_{\T} (Q_k f)(t^{d_k})(Q_k g)(t^{d_k}) W_k(t)\dd(t) + o(1)
      = \int_{\T} Q_k f\,Q_k g\dd + o(1).
    \]
    Since the two functionals on \(E \inj Y\) are contractive for every \(k\),
    the same formula holds for \(G\) by density.
    Thus \(\Lambda(F)=[1]\).
    Since \(\Lambda\) is a contraction vanishing on \(\M\), we obtain \(\operatorname{dist}(F,\M)=1\).
    It follows from Lemma~\ref{ob} that \(d_F\) is outer as a derivation into \(\M\)
    and that neither \(\B(X)\) nor \(\Ha\) has the AP.
    On the other hand, \(d_F\) is inner as a derivation into \(\E\) by its definition.
  \end{proof}

  \begin{corollary}
    The disc algebra \(A(\D)\) does not have the uniform approximation property.
  \end{corollary}

  \begin{proof}
    Suppose that \(A(\D)\) has the UAP.
    By \cite[remark following Question~8]{L}, its bidual also has the UAP.
    By \cite[Example~4.4.2]{GK},
    there is a bounded projection \(P\) from \(A(\D)^{**}\) onto \(\Ha(\D)\).
    Let \(T\) be a finite-rank operator on \(A(\D)^{**}\) which fixes
    a finite-dimensional subspace of \(\Ha\) pointwise.
    Then \(PT|_{\Ha}\) fixes the same subspace pointwise,
    has rank at most \(\operatorname{rank}T\) and has norm at most \(\|P\|\|T\|\).
    Thus \(\Ha\) has the UAP and hence the AP, which contradicts the theorem.
  \end{proof}

\end{document}